\documentclass[11pt,twoside]{amsart}
\usepackage[english]{babel}
\usepackage{microtype}
\usepackage{amsmath, amsthm, amssymb, amsfonts}
\usepackage{latexsym}
\usepackage{graphicx}
\usepackage{pdfpages}
\usepackage {bm}
\usepackage {indentfirst}

\usepackage{hyperref,cite}
\usepackage{mathrsfs}

\advance\hoffset by -1.5cm

\newcommand{\D}{\mathcal{D}}
\newcommand{\C}{\mathbb{C}}
\newcommand{\N}{\mathbb{N}}

\newcommand{\Z}{\mathbb{Z}}

\newcommand{\R}{\mathcal{R}}
\newcommand{\h}{\mathcal{H}}
\newcommand{\m}{\mathcal{M}}
\newcommand{\ka}{\mathcal{K}}
\newcommand{\el}{\mathcal{L}}

\newtheorem{example}{Example}[section]
\newtheorem{theorem}[example]{Theorem}
\newtheorem{lemma}[example]{Lemma}

\newtheorem{proposition}[example]{Proposition}
\newtheorem{corollary}[example]{Corollary}
\newtheorem{remark}[example]{Remark}

\numberwithin{equation}{section}

\usepackage{xcolor}
\newcommand{\EE}{\mathcal E}
\newcommand{\FF}{\mathcal F}
\newcommand{\YY}{\mathcal Y}
\newcommand{\bs}{B_\sigma}
\newcommand{\ds}{D_\sigma}
\newcommand{\JM}{J_{\m}}
\newcommand{\JH}{J_{\h}}
\newcommand{\prfpart}[1]{\par\smallskip\noindent\textit{#1}\enspace}
\hypersetup{hidelinks}
\begin{document}
\title[Commutant lifting with two-isometries]{Commutant lifting with two-isometries\\under growth conditions}
\author[L. Suciu]{Laurian Suciu}
\address{Lucian Blaga University of Sibiu\newline
  \hspace*{\parindent}Department of Mathematics and Informatics, Sibiu, Romania}
\email{laurians2002@yahoo.com}
\begin{abstract}
We give a sufficient condition on the powers of a Hilbert space operator for the existence of a minimal analytic $2$-isometric lifting. The condition holds for every power bounded operator and also allows growth of order $n^\alpha$ for $\alpha<1/4$. The proof factors the positive powers of the operator through the off-diagonal entries of the powers of a Brownian isometry. A second construction gives, for each $\varepsilon>0$, one analytic $2$-isometric lifting on which the entire commutant lifts by a unital algebra homomorphism of norm at most $1+\varepsilon$. At the endpoint we construct a weighted Foguel--Hankel operator $T$ with $\|T^n\|\asymp n^{1/4}$ that admits no $2$-isometric lifting. We also show that the adjoint of a $2$-isometry admits a $2$-isometric lifting if and only if the original operator is an isometry.
\end{abstract}
\maketitle
\section{Introduction and preliminaries}

If $T$ is a contraction on a Hilbert space $\h$, its minimal isometric lifting recovers $T$ by compression and preserves all its powers. The classical lifting theorem of Sz.-Nagy and Foias gives a further property of the same isometry: each operator commuting with $T$ lifts to an operator of the same norm commuting with that isometry \cite[Ch.~II, Sec.~2, Thm.~2.3]{NF}. Foias and Frazho \cite[Chs.~VIII and XI]{FF} use this norm-preserving lifting to construct solutions of classical interpolation problems. Two questions arise when the assumption $\|T\|\le1$ is replaced by a bound on the sequence $\{\|T^n\|\}$. What can take the place of the isometric lifting? Once a lifting has been chosen, how much of the commutant of $T$ can it carry?

We work in the given Hilbert space norm. A \emph{lifting} of $T\in \mathcal{B}(\h)$ consists of an operator $S\in \mathcal{B}(\ka)$ and an isometry $J:\h\to\ka$ satisfying $J^*S=TJ^*$. Equivalently, $S^*J=JT^*$, so $J\h$ is invariant for $S^*$ and the compression of $S$ to $J\h$ represents $T$. The lifting is \emph{minimal} when $\ka=\bigvee_{n\ge0}S^nJ\h$, where $\bigvee$ denotes closed linear span. We call $S$ \emph{analytic} if $\bigcap_{n\ge1}S^n\ka=\{0\}$. All Hilbert spaces are complex, and inner products are linear in the first argument.

An isometric lifting forces $\|T\|\le1$. A $2$-isometry allows a different growth law. Writing $\Delta_S=S^*S-I$, we call $S$ a $2$-isometry if $S^{*2}S^2-2S^*S+I=0$, or equivalently $S^*\Delta_S S=\Delta_S$. Telescoping gives $S^{*n}S^n=I+n\Delta_S$ for $n\ge0$. Since the left-hand side is positive for every $n$, $\Delta_S\ge0$. In particular a compression arising from a lifting must satisfy $\|T^n\|^2\le 1+n\|\Delta_S\|$. How far such estimates go towards the existence of a lifting is a different question at each order. The authors of \cite{BMS} obtained an analytic expansive $3$-isometric lifting for every power bounded operator \cite[Cor.~2.5]{BMS} and asked whether order two always suffices \cite[Problem~2.9]{BMS}.

A weighted shift model already gives an analytic lifting on a separable Hilbert space. Indeed, by M\"uller's theorem \cite[Cor.~2.3]{Muller}, applied to $T^*$, there are a backward weighted shift $B$ and an isometry $J$ such that $BJ=JT^*$. Taking adjoints gives $J^*B^*=TJ^*$, so the forward weighted shift $B^*$ lifts $T$. The weights in this model need not give a $2$-isometry. The growth condition below allows us to require both analyticity and the $2$-isometric identity.

Our sufficient condition is

\begin{equation}\label{growth}
 G(T)=\sum_{n=0}^{\infty}\frac{\|T^n\|^2}{(n+1)^{3/2}}<+\infty .
\end{equation}

For a power bounded $T$, convergence of the series follows by comparison with $\sum_{n\ge0}(n+1)^{-3/2}$. Thus Theorem~\ref{thm:lift} answers the question in \cite[Problem~2.9]{BMS} affirmatively and gives an analytic minimal lifting. The same comparison allows $\|T^n\|=O((n+1)^\alpha)$ for $0\le\alpha<1/4$. At $\alpha=1/4$ the comparison series is harmonic. A logarithmic improvement suffices, as we show below. This endpoint concerns the series in \eqref{growth}. Example~\ref{ex:weighted-shifts} also exhibits a $2$-isometry for which the series diverges.

We close Section~\ref{sec:comm} with two results on the existence of $2$-isometric liftings. At the critical exponent $1/4$, operators with the same order of power growth can have different lifting properties. In Proposition~\ref{prop:quarter-power-no-lifting}, a concave weighted shift $W$ admits a $2$-isometric lifting, whereas the associated Foguel--Hankel operator $T$ has the same order of power growth and admits no such lifting. The construction uses the uniform estimate in \cite{Balister} for Rudin--Shapiro sums over intervals. Proposition~\ref{prop:adjoint-of-two-isometry} gives a related distinction even when the power norms agree exactly. A $2$-isometry and its adjoint have identical power norms, but the adjoint admits a $2$-isometric lifting only when the original operator is an isometry.

Earlier results reach order two through additional structure on $T$ or on the lifting. With $\Delta_2(T)=T^{*2}T^2-2T^*T+I$, the inequalities $\Delta_2(T)\le0$ and $\Delta_2(T)\ge0$ define concavity and convexity, respectively. The concave case is treated in \cite{BSconc}. For a convex operator, the necessary bound $\sup_{n\ge0}\|T^n\|^2/(n+1)<\infty$ is also sufficient, even for a lifting whose restriction to $\ka\ominus J\h$ is an isometry \cite[Thm.~3.2]{BMS}. Another route is through the identity $T^*AT=A$ with $A$ positive and invertible. It characterizes similarity to an isometry and yields a minimal lifting of type~I \cite[Cor.~3.12]{BS}. Related results for convex and expansive liftings and for Brownian extensions appear in \cite{MS,SucBrown}. The higher-order counterparts under convexity and concavity assumptions are developed in \cite{SucHigh}. Condition \eqref{growth} concerns $T$ alone and requires neither sign for $\Delta_2(T)$.

Section~\ref{sec:powers} starts with the upper triangular matrices of Brownian isometry theory \cite{AS}. In their $n$th power the off-diagonal column contains $n$ consecutive powers of an isometry. With a bilateral shift in the lower corner, we construct two fixed operators $X,Y$ so that this column $C_n$ satisfies $X^*C_nY=T^n$ for every $n\ge1$. The two binomial series in \eqref{series} explain the exponent $3/2$: distributing one coefficient over $m+1$ coordinates gives the same summability weight on both sides of the factorization. A second Brownian matrix cancels the diagonal contribution. Restricting the resulting power dilation to the space generated by $J\h$ gives the lifting and its minimality.

Section~\ref{sec:comm} keeps the coordinate action of the commutant visible throughout the construction. Its first output is a surjection intertwining the model with $T$. Its adjoint need not be isometric. A fixed-point argument changes the model subspace inside the original Hilbert space and turns the surjection into a coisometry. For each $\varepsilon>0$ we thereby obtain one pair $(S,J)$ and a unital homomorphism $\Phi:\{T\}'\to\{S\}'$ with $J^*\Phi(A)=AJ^*$ and $\|\Phi(A)\|\le(1+\varepsilon)\|A\|$ for every $A$. The pair can depend on $T$ and $\varepsilon$ and is common to all $A$. The weighted intertwining problem of Biswas, Foias and Frazho \cite{BFF} provides a related setting in which the bound on the lifted operator enters the problem explicitly.

There is also a function-theoretic reason to require analyticity. Richter's model for cyclic analytic $2$-isometries \cite{R} and Olofsson's operator-valued Dirichlet model \cite{O} realize such operators as multiplication by $z$. In the cyclic case Shimorin obtained a norm-preserving commutant lifting theorem from the complete Nevanlinna--Pick property \cite{Sh}; see also the multiplier lifting theorem of Ball, Trent and Vinnikov \cite{BTV}. Luo and Rydhe \cite[Thm.~7.1]{LR} extend the norm-preserving conclusion to every cyclic analytic concave operator $S$: for each compression of $S$ to a closed $S^*$-invariant subspace, every operator commuting with the compression lifts to an operator of the same norm commuting with $S$. These results concern the kernel of a given function space and its compressions. Here the starting datum is $T$, and the construction chooses a model for its particular compression. Theorem~\ref{thm:commutant} gives simultaneous liftings for that compression without a Pick-kernel hypothesis. The norm estimate and the question of minimality for this common lifting are recorded at the end of Section~\ref{sec:comm}.

Throughout, $\N=\{0,1,\ldots\}$. For a Hilbert space $\D$ we use $\ell^2(\N,\D)$ and $\ell^2(\Z,\D)$ for square-summable one-sided and bilateral sequences. We write $J_{\D}d=(d,0,\ldots)$ and $V_{\D}(d_0,d_1,\ldots)=(0,d_0,d_1,\ldots)$. For a closed subspace $\m$ of $\el$, $J_{\m}:\m\to\el$ denotes inclusion whenever the ambient space is specified; its adjoint is the orthogonal projection with values in $\m$.
\medskip

\section{Two-isometric liftings induced by growth conditions}
\label{sec:powers}
In this section we construct a $2$-isometric lifting for the operators which
satisfy the condition \eqref{growth}. In fact, we get a $2$-isometric power
dilation, whence we extract a $2$-isometric lifting. We begin with a useful
result concerning the sub-Brownian isometries, where the proof
is given for completion. For the Brownian block construction see Agler and Stankus \cite{AS}.

\begin{lemma}\label{lem:brownian}
Let $L$ be an isometry on a Hilbert space $\D$, and let $\bs$ be the
operator on $\ell^2(\N,\D)\oplus\D$ with the representation
\begin{equation}\label{brownian}
 \bs=\begin{pmatrix}V_{\D}&\sigma J_{\D}\\ 0&L\end{pmatrix},
\end{equation}
where $V_{\D}$ is the unilateral shift on $\ell^2(\N,\D)$, $J_{\D}$
is the natural embedding of $\D$ into $\ell^2(\N,\D)$, while $\sigma>0$
is a scalar. Then $\bs$ is an analytic $2$-isometry such that, for $n\ge1$
and $d\in\D$,
\begin{equation}\label{powers}
 \bs^n=\begin{pmatrix}V_{\D}^n&\sigma Q_n\\0&L^n\end{pmatrix},
 \qquad Q_nd=(L^{n-1}d,\ldots,Ld,d,0,\ldots),
\end{equation}
and $J_{\D}^*Q_n=L^{n-1}$, $\|\bs\|=\sqrt{1+\sigma^2}$.
\end{lemma}
\begin{proof}
It is immediate by using \eqref{brownian} and the fact that $V_{\D}^*J_{\D}=0$.
\[
 \Delta_{\bs}=\bs^*\bs-I=0\oplus\sigma^2 I,\qquad
 \bs^*\Delta_{\bs}\bs=\Delta_{\bs}.
\]
So $\bs$ is a $2$-isometry with $\|\bs\|=\sqrt{1+\sigma^2}$.

Now the representations \eqref{powers} can be obtained by induction. For
$n=1$ one has $Q_1=J_{\D}$. Assuming that the relations \eqref{powers}
are true for $n\ge 1$, we obtain the operators $V_{\D}^{n+1}$ and $L^{n+1}$
on the diagonal of $\bs^{n+1}=\bs \bs^n$, and
\[
 P_{\ell^2(\N,\D)}\bs^{n+1}|_{\D}=\sigma(V_{\D}Q_n+J_{\D}L^n).
\]

But
\[
 \begin{aligned}
 (V_{\D}Q_n+J_{\D}L^n)d
 &=(0,Q_nd)+(L^nd,0)\\
 &=(L^nd,L^{n-1}d,\ldots,d,0,\ldots),\qquad d\in\D .
 \end{aligned}
\]
So the relations \eqref{powers} hold, and we also have $J_{\D}^*Q_n=L^{n-1}$,
$n\ge1$.

To check the analyticity of $\bs$, let $(e,d)\in\bigcap_{n\ge1}\R(\bs^n)$,
where $e\in\ell^2(\N,\D)$, $d\in\D$. So there exist $e_n\in\ell^2(\N,\D)$,
$d_n\in\D$ such that $(e,d)=\bs^n(e_n,d_n)$ for every $n\ge1$.
Then $d=L^nd_n$, so $\|d_n\|=\|d\|$, $L$ being an isometry. But the first
$n$ entries of $\bs^n e_n=V_{\D}^ne_n$ vanish. Therefore the first $n$
entries of $e=V_{\D}^ne_n+\sigma Q_nd_n$ are those of $\sigma Q_nd_n$,
each of norm $\sigma\|d\|$. It follows that $\|e\|^2\ge n\sigma^2\|d\|^2$
for every $n\ge1$. This implies $d=0$, so $d_n=0$ and finally
$e=V_{\D}^ne_n\in\R(V_{\D}^n)$ for every $n\ge1$, hence $e=0$. Conclude that $\bigcap_{n\ge1}\R(\bs^n)=\{0\}$, this meaning that $\bs$ is
analytic.
\end{proof}

The following result refers to a factorization of the powers of an operator
which satisfies the condition \eqref{growth}. For this we use the
coefficients of two power series, namely
\begin{equation}\label{series}
 \frac{1}{(1-z)^{3/4}}=\sum_{p=0}^{\infty}a_pz^p,\qquad
 \frac{1}{(1-z)^{1/4}}=\sum_{q=0}^{\infty}b_qz^q
 \qquad (|z|<1).
\end{equation}
Since their product is $(1-z)^{-1}$ we have
\begin{equation}\label{convolution}
 \sum_{p+q=m}a_pb_q=1\qquad(m\ge0).
\end{equation}
In addition, since for $0<\theta<1$ the coefficient of $z^p$
in $(1-z)^{-\theta}$ is $\prod_{j=1}^{p}(1-(1-\theta)/j)$, by using the
inequalities $1-u\le e^{-u}$ and $\log(p+1)\le\sum_{j=1}^{p}1/j$, one can
obtain that
\begin{equation}\label{coeffbounds}
 a_p\le(p+1)^{-1/4},\qquad b_q\le(q+1)^{-3/4}\qquad(p,q\ge0).
\end{equation}

\begin{proposition}\label{prop:factor}
Let $T\in \mathcal{B}(\h)$ be an operator satisfying the condition \eqref{growth}.
Then $T^n$ can be factorized in the form
\begin{equation}\label{factor}
 T^n=X^*C_nY\qquad(n\ge1),
\end{equation}
where the three operators are as follows.
\begin{itemize}
\item[\textup{a)}] $X:\h\to\EE:=\ell^2(\N,\D)$, $\D:=\ell^2(\Z,\h)$, $X$ being
given by $((Xh)_j)(p)=0$ for $p<0$ and
\[
 ((Xh)_j)(p)=\frac{a_{j+p}}{j+p+1}(T^*)^{j+p}h
 \qquad(h\in\h,\ j,p\ge0).
\]
\item[\textup{b)}] $Y:\h\to\D$ is $(Yh)(-q)=b_q T^{q+1}h$ for $h\in\h$
and $q\ge0$, and $(Yh)(p)=0$ for $p>0$, where $b_q$ and $a_m$ are the coefficients defined above in \eqref{series}.

\item[\textup{c)}] $C_n:\D\to\EE$ for $n\ge1$
is the operator $Q_n$ from \eqref{powers} induced by the bilateral shift $U$, given by $(Ud)(p)=d(p-1)$ for $d\in \mathcal{D}$, $p\in \mathbb{Z}$.
\end{itemize}
\end{proposition}
\begin{proof}
a) The definition of $X$ shows that for every $h\in\h$, $Xh\in\EE$, so
$Xh=\{(Xh)_j\}_{j\in\N}\in\ell^2(\N,\D)$ with
$(Xh)_j\in\D=\ell^2(\Z,\h)$, this meaning that
$(Xh)_j=\{[(Xh)_j]_p\}_{p\in\Z}$ with $[(Xh)_j]_p\in\h$. This
justifies that $X$ is defined with respect to two indices $j$ and $p$. We remark that for any integer
$m\ge0$ there exist exactly $m+1$ pairs $(j,p)$ with $j+p=m$. The
coefficients $a_m$ from \eqref{series} are shared equally among these pairs.
Thus we infer by \eqref{coeffbounds} that
\begin{equation}\label{xbound}
 \|Xh\|^2=\sum_{m=0}^{\infty}\frac{a_m^2}{m+1}\|T^{*m}h\|^2
 \le\left(\sum_{m=0}^{\infty}\frac{\|T^m\|^2}{(m+1)^{3/2}}\right)\|h\|^2
 \qquad(h\in\h),
\end{equation}
which yields $\|X\|^2\le G(T)$, by \eqref{growth}. So $X$ is well defined
as an operator in $\mathcal{B}(\h,\EE)$.

b) A similar argument for the operator $Y$ shows (using \eqref{coeffbounds}) that
\begin{equation}\label{ybound}
 \begin{aligned}
 \|Yh\|^2
 &=\sum_{q=0}^{\infty}b_q^2\|T^{q+1}h\|^2
   =\sum_{n=1}^{\infty}b_{n-1}^2\|T^nh\|^2\\
 &\le\sum_{n=1}^{\infty}\frac{\|T^nh\|^2}{n^{3/2}}
 \le 2^{3/2}\left(\sum_{n=0}^{\infty}
 \frac{\|T^n\|^2}{(n+1)^{3/2}}\right)\|h\|^2
 \end{aligned}
\end{equation}
for every $h\in\h$. Here we also used the fact that
$n^{-3/2}\le2^{3/2}(n+1)^{-3/2}$ for $n\ge1$. So we infer that
$\|Y\|^2\le2^{3/2}G(T)$, hence $Y$ is well defined as an operator in
$\mathcal{B}(\h,\D)$.

c) Concerning the operators $C_n:\D\to\EE$ for $n\ge1$ induced by the
bilateral shift $U$ on $\D=\ell^2(\Z,\h)$, we have from \eqref{powers} that
\[
 C_nd=(U^{n-1}d,U^{n-2}d,\ldots,Ud,d,0,0,\ldots),\qquad d\in\D .
\]
So $C_nd$ has only the first $n$ coordinates nonzero, for $d\ne0$.

To prove the factorization \eqref{factor} of $T^n$, we fix $n\ge1$ and
$h,g\in\h$. Using the above definitions of $X$, $Y$ and $C_n$, and
grouping the terms in $X$ by $m=j+p$, we obtain the following inner
product as a finite sum, namely
\[
 (C_nYh,Xg)=\sum_{j=0}^{n-1}\sum_{q=0}^{n-1-j}
 b_q\frac{a_{n-1-q}}{n-q}
 \bigl(T^{q+1}h,(T^*)^{n-q-1}g\bigr).
\]
Here we have in view that only the coordinates $0,1,\ldots,n-1$ appear
effectively in $C_nYh$. In coordinate $j$, the shift $U^{n-1-j}$ moves the
entry $(Yh)(-q)$ to the site $p=n-1-j-q$. Thus only the finitely many
triples $j,p,q\ge0$ satisfying $j+p+q=n-1$ enter the inner product above.

The multiplier of this inner product in its sum is, by \eqref{convolution},
\[
 \sum_{j+p+q=n-1}\frac{a_{j+p}b_q}{j+p+1}
 =\sum_{m+q=n-1}\frac{(m+1)a_mb_q}{m+1}=1.
\]
This finally gives $(C_nYh,Xg)=(T^nh,g)$ for $h,g\in\h$, that is, the
desired factorization $X^*C_nY=T^n$ for $n\ge1$.
\end{proof}

The estimations of $\|Xh\|$ and $\|Yh\|$ in this proof explain the choice of
the two binomial coefficients $a_n$ and $b_n$ from the series \eqref{series},
because both $a_n^2/(n+1)$ and $b_n^2$ are bounded by $(n+1)^{-3/2}$ from
the condition \eqref{growth}.

Now using the relation \eqref{factor} we want to obtain even a $2$-isometric
power dilation for $T$. So we must find an isometry $J$ and a $2$-isometry
$R$ with $J^*R^nJ=T^n$ for $n\ge0$. In this sense we have in view the
Brownian isometries $\bs$ from \eqref{brownian} together with entries
$V_{\D}$, $J_{\D}$ and $L$. We first give a completion of
Lemma~\ref{lem:brownian} in the following.

\begin{lemma}\label{lem:cancel}
Let $L$ be an isometry on $\D$, $\sigma\ge2$ be a scalar, and
$\ds:\D\to\ell^2(\N,\D)\oplus\D$ be the operator
\[
 \ds d=\left(-\frac{2}{\sigma}J_{\D}L^*d,d\right)\qquad(d\in\D).
\]
Then $\ds^*\bs^n\ds=-L^n$ for $n\ge1$, and
$\ds^*\ds=I+(4/\sigma^2)LL^*\le2I$.
\end{lemma}
\begin{proof}
Meaning $\ds$ as a column operator from $\D$ into
$\ell^2(\N,\D)\oplus\D$, we get
$\ds^*=[-\frac{2}{\sigma}LJ_{\D}^*\quad I_{\D}]$. Thus with the
representations from \eqref{powers} we obtain for $n\ge1$,
\[
 \begin{aligned}
 \ds^*\bs^n\ds
 &=\frac{4}{\sigma^2}LJ_{\D}^*V_{\D}^nJ_{\D}L^*
   -2LJ_{\D}^*Q_n+L^n\\
 &=-2L^n+L^n=-L^n.
 \end{aligned}
\]
At $n=0$ we have $\bs^0=I$, so $\ds^*\ds=I+(4/\sigma^2)LL^*$.
Since $LL^*$ is a projection, $LL^*\le I$, while $\sigma\ge2$, it follows that $\ds^*\ds\le2I$.
\end{proof}

Now we give the main result of this section.
\begin{theorem}\label{thm:lift}
Let $T\in \mathcal{B}(\h)$ be such that $T$ satisfies the condition \eqref{growth}.
Then $T$ admits a minimal analytic $2$-isometric lifting $S$ on a space
$\ka$ such that $\|S\|\le\sqrt{1+\sigma^2}$, where
\begin{equation}\label{sigma}
 \begin{aligned}
 \sigma&=\max\{2,3\|X^*X+Y^*Y\|\},\\
 \|X^*X+Y^*Y\|&\le(1+2^{3/2})\sum_{n=0}^{\infty}
                         \frac{\|T^n\|^2}{(n+1)^{3/2}},
 \end{aligned}
\end{equation}
$X,Y$ being the operators from \eqref{factor}.
\end{theorem}
\begin{proof}
Consider the spaces $\D=\ell^2(\Z,\h)$, $\EE=\ell^2(\N,\D)$ and
$\FF=\EE\oplus\D$. Use Proposition \ref{prop:factor} to choose the operators $X,Y,U$. Define 
\begin{equation}\label{column}
 Z=\begin{bmatrix}X\\Y\end{bmatrix}:\h\to\FF,\qquad
 L=\begin{pmatrix}V_{\D}&0\\0&U\end{pmatrix}\in \mathcal{B}(\FF),
\end{equation}
where $V_{\D}$ is the unilateral shift on $\ell^2(\N,\D)$. Clearly,
$L$ is an isometry. It and the $2$-isometry $\bs(U)$ from \eqref{brownian}
induced by the unitary $U$ (instead of $L$) satisfy the relations
\[
 Z^*\bs^n(U)Z=X^*V_{\D}^nX+Y^*U^nY+\sigma X^*C_nY
              =Z^*L^nZ+\sigma T^n .
\]
Here $C_n:\D\to\EE$ is defined by means of $U$ by the relation from
\eqref{powers}.

Now choose $\sigma=\max\{2,3\|Z\|^2\}$, and put
$\YY=\ell^2(\N,\FF)\oplus\FF$.
Let $\bs\in \mathcal{B}(\YY)$ and $\ds:\FF\to\YY$ be the operators from
Lemma~\ref{lem:cancel} induced by $L\in \mathcal{B}(\FF)$ from \eqref{column}.
Also, we define the operators $W_0\in \mathcal{B}(\FF\oplus\YY)$ and
$J_0:\h\to\FF\oplus\YY$ by
\[
 W_0=\bs(U)\oplus\bs,\qquad
 J_0h=\frac{1}{\sqrt{\sigma}}(Zh,\ds Zh)\qquad(h\in\h).
\]
Since $(\ds Z)^*\bs^n\ds Z=-Z^*L^n Z$ by Lemma~\ref{lem:cancel},
we obtain
\[
 J_0^*W_0^nJ_0=\frac1{\sigma}\big[(Z^*L^nZ+\sigma T^n)-Z^*L^nZ\big]
 =T^n\qquad(n\ge1),
\]
and
\[
 \|J_0h\|^2=\frac1{\sigma}(\|Zh\|^2+\|\ds Zh\|^2)
 \le\frac{3\|Z\|^2}{\sigma}\|h\|^2\le\|h\|^2\qquad(h\in\h).
\]
Here we use the fact that $\sigma\ge2$, which gives
$\|\ds Zh\|^2\le2\|Zh\|^2$, which makes $J_0$ a
contraction.

Let $D_0=(I-J_0^*J_0)^{1/2}\in \mathcal{B}(\h)$. Consider the Hilbert space
\[
 \el=(\FF\oplus\YY)\oplus\ell^2(\N,\h)
\]
and the operators $ W\in \mathcal{B}(\el)$ and $J:\h\to\el$ defined by
\begin{equation}\label{dilation}
 W=W_0\oplus V_{\h},\qquad J=\begin{bmatrix}J_0\\\JH D_0\end{bmatrix},
\end{equation}
where $\JH$ is the natural embedding of $\h$ into $\ell^2(\N,\h)$.
Since $W_0$ is $2$-isometric (by Lemma~\ref{lem:brownian}) and $V_{\h}$
is an isometry, we have that $W$ is a $2$-isometry on $\el$. On the other
hand, one has $J^*J=J_0^*J_0+D_0^*D_0=I$, that is, $J$ is an isometry.

In addition, for $n\ge1$ we obtain
\[
 J^*W^nJ=J_0^*W_0^nJ_0+D_0\JH^*V_{\h}^n\JH D_0
        =J_0^*W_0^nJ_0=T^n,
\]
because $D_0\JH^*V_{\h}^n\JH D_0=0$ $(n\ge1)$ for the forward shift
$V_{\h}$. Hence $W$ is a $2$-isometric power dilation on $\el$ for the
operator $T$.

Next we take $\ka=\bigvee_{n\ge0}W^nJ\h$, which is an invariant subspace
for $W$. Then $S=W|_{\ka}$ is a $2$-isometry, and we have
\[
 J^*SW^nJh=T^{n+1}h=TJ^*W^nJh\qquad(h\in\h,\ n\ge0),
\]
having in view that $W$ is a power dilation for $T$. Since the elements
$W^nJh$ are generators for $\ka$, it follows that
$J^*|_{\ka}\, S=TJ^*|_{\ka}$. Since $J^*:\el\to\h$ is a coisometry, $P=JJ^*|_{\ka}$ is the orthogonal projection on $J\h$ in $\ka$. By identifying $h\in\h$ with $Jh\in\ka$, $P$ becomes the
projection of $\ka$ onto $\h$, while the above relation becomes $PS=TP$.
This means that $S$ is a lifting for $T$, this being even a minimal lifting
(by definition of $\ka$).

In addition, since $W_0$ is analytic (by Lemma~\ref{lem:brownian}) and
$V_{\h}$ is a shift operator, $W$ in \eqref{dilation} and later $S=W|_{\ka}$
are also analytic. Finally, we infer that
\[
 \|S\|\le\|W\|\le\|W_0\|\le\sqrt{1+\sigma^2},
\]
where $\sigma=\max\{2,3\|Z\|^2\}$ and
$\|Z\|^2=\|X^*X+Y^*Y\|\le(1+2^{3/2})G(T)$ by the inequalities
\eqref{xbound} and \eqref{ybound}, where $G(T)$ is the constant from
\eqref{growth}. This completes the proof.
\end{proof}

\begin{corollary}\label{cor:growth}
Every operator $T\in \mathcal{B}(\h)$ which satisfies one of the following
conditions admits a minimal analytic $2$-isometric lifting:
\begin{itemize}
\item[\textup{(i)}] $\|T^n\|=O[(n+1)^\alpha]$ as $n\to\infty$, for some $\alpha$ with $0\le\alpha<1/4$;
\item[\textup{(ii)}] $\displaystyle\|T^n\|=O\!\left(\frac{(n+1)^{1/4}}{[\log(n+2)]^\beta}\right)$ as $n\to\infty$,
for some $\beta>1/2$;
\item[\textup{(iii)}] $\displaystyle\sum_{n=1}^{\infty}
 \frac{M_{2^{n+1}}(T)^2}{2^{n/2}}<+\infty$, where
 $
 M_p(T)=\max_{0\le q\le p}\|T^q\|\qquad(p>0).
 $
\end{itemize}
\end{corollary}
\begin{proof}
Each assumption from (i)--(iii) implies the condition \eqref{growth}. Thus
by (i) we have $\|T^n\|^2/(n+1)^{3/2}\le\xi(n+1)^{2\alpha-3/2}$, where
$\xi>0$ is a constant and $2\alpha-3/2<-1$ for $\alpha<1/4$, which gives
\[
 G(T)\le\xi\sum_{n=0}^{\infty}\frac1{(n+1)^{3/2-2\alpha}}<+\infty.
\]
Assumption (ii) yields
$\|T^n\|^2/(n+1)^{3/2}\le \xi /\big((n+1)[\log(n+2)]^{2\beta}\big)$,
therefore for $\beta>1/2$,
\[
 G(T)\le \xi \sum_{n=0}^{\infty}\frac{1}{(n+1)[\log(n+2)]^{2\beta}}<\infty.
\]

Under the condition of (iii), we have for each $n\ge1$,
\[
 \sum_{2^n\le j<2^{n+1}}\frac{\|T^j\|^2}{(j+1)^{3/2}}
 \le 2^n\,2^{-3n/2}M_{2^{n+1}}(T)^2=2^{-n/2}M_{2^{n+1}}(T)^2 .
\]
This clearly implies
\[
 G(T)=\sum_{j=0}^{\infty}\frac{\|T^j\|^2}{(j+1)^{3/2}}
 \le 1+ \frac{\|T\|^2}{2^{3/2}}+\sum_{n=1}^{\infty}\frac{M_{2^{n+1}}(T)^2}{2^{n/2}}<+\infty .
\]

Hence the three conditions from (i), (ii) and (iii) assure the condition
\eqref{growth}, i.e., $G(T)<+\infty$, and then one can apply
Theorem~\ref{thm:lift} for each case, to obtain the conclusion on $T$.
\end{proof}

As a consequence one obtains the following result which solves Problem~2.9 in \cite{BMS}.
\begin{corollary}\label{cor:pb}
Every power bounded operator admits a minimal analytic $2$-isometric lifting.
\end{corollary}
Indeed, if $T$ is power bounded then $T$ verifies the condition (i) for
$\alpha=0$. It includes every polynomially bounded operator $T$, meaning that
$\|P(T)\|\le K\max_{|z|=1}|P(z)|$, where $K>0$ is a constant, while $P(z)$ is any scalar analytic polynomial on the unit disc in $\mathbb C$.

But the condition (i) does not refer only to power bounded operators, as one
can see from the following.

\begin{example}\label{ex:weighted-shifts}
On $\ell^2(\N,\mathbb C)$ with the standard basis $\{e_k\}_{k\ge0}$, we
take the operators $T_\alpha$ defined by weights as
\[
 T_\alpha e_k=\left(\frac{k+2}{k+1}\right)^\alpha e_{k+1}
 \qquad(\alpha\ge0,\ k\ge0).
\]
It is easy to show that
$\|T_\alpha^ne_k\|=[(k+n+1)/(k+1)]^\alpha$, and later one infers
that $\|T_\alpha^n\|=(n+1)^\alpha$ for $n\ge0$.

Thus, when $0<\alpha<1/4$ this gives explicit examples of operators with
unbounded powers covered by Corollary~\ref{cor:growth}(i).
For $\alpha=1/4$ the series in \eqref{growth} is not convergent, so
Theorem~\ref{thm:lift} cannot be applied to $T_{1/4}$. However, for $0<\alpha<1/2$, each sequence $n\mapsto(1+n/(k+1))^{2\alpha}$ is concave. The images of different $e_k$ under each power are orthogonal, so $\Delta_2(T_\alpha)\le0$ on the whole space. In particular $T_{1/4}$ has a $2$-isometric lifting by \cite{BSconc}, although its series \eqref{growth} is harmonic.

On the other hand, for $\alpha=1/2$ the operator $T_{1/2}$ is itself a $2$-isometry, since
$\|T_{1/2}^ne_k\|^2=1+n/(k+1)$, which is an affine relation in $n$, and the
images for different $k$ are orthogonal. But the condition \eqref{growth} is
not satisfied for $T_{1/2}$, hence \eqref{growth} is just a sufficient
condition for the existence of a $2$-isometric lifting.
\end{example}

Another interesting case in this context may be mentioned.
\begin{proposition}\label{prop:square-estimate}
If for $T\in \mathcal{B}(\h)$ there exists a constant $K>0$ such that
\begin{equation}\label{squares}
 \sum_{n=0}^{\infty}\frac{\|T^{*n}h\|^2+\|T^nh\|^2}{(n+1)^{3/2}}
 \le K\|h\|^2\qquad(h\in\h),
\end{equation}
then $T$ admits a minimal analytic $2$-isometric lifting.
\end{proposition}
\begin{proof}
The same argument as in the proof of Theorem~\ref{thm:lift} can be used,
because the condition \eqref{squares} permits us to show the boundedness of
the operators $X$ and $Y$, as in \eqref{xbound} and \eqref{ybound},
respectively. Indeed, for $X$ we have $\|Xh\|^2\le K\|h\|^2$, and also
$\|Yh\|^2\le2^{3/2}K\|h\|^2$, for every $h\in\h$. Clearly, here we use
\eqref{squares} and some intermediate inequalities from \eqref{xbound}
and \eqref{ybound}.

Every subsequent step in the proof uses only the boundedness of $X,Y$ and
the factorization \eqref{factor}, which lead to the desired conclusion.
We omit other details.
\end{proof}

\begin{remark}\label{rem:power-bounded-lifting}
	\rm
If $T$ is power bounded then $T$ satisfies \eqref{squares}. But the
$2$-isometric lifting $S$ on $\ka$ for $T$ obtained by Theorem~\ref{thm:lift}
does not necessarily satisfy $S^*SJ\h\subset J\h$. However, if $T$ is also
expansive then $T$ is similar to an isometry. In this case $T$ has a
$2$-isometric lifting $S_0$ on $\ka_0\supset\h$ with
$S_0|_{\ka_0\ominus\h}$ an isometry, so $S_0^*S_0\h\subset\h$
(see \cite[Corollary~3.12]{BS}). Also, if $T$ is convex it admits a lifting of the form described above, by using power boundedness of $T$ (see \cite[Theorem~3.2]{BMS}).
\end{remark}

We now determine when the particular lifting constructed in the proof of
Theorem~\ref{thm:lift} is satisfying $S^*SJ\h\subset J\h$.

\begin{proposition}\label{prop:type-II-concrete-lifting}
	Let $T\in \mathcal{B}(\mathcal H)$ satisfy\/ {\rm \eqref{growth}}, and let $(S,J)$ be the
	minimal analytic $2$\nobreakdash-isometric lifting constructed in the proof of
	Theorem~\ref{thm:lift}, with $X$ and $Y$ as in Proposition~\ref{prop:factor}. Then
	$S^*S J\mathcal H\subseteq J\mathcal H$ if and only if $T=0$.
	
\end{proposition}

\begin{proof}
	Put $\Delta_S=S^*S-I_{\mathcal K}$. We first compute the operators
	$J^*\Delta_S S^nJ$ for $n\geq 0$. Recall that $S=W|_{\mathcal K}$,
	where $\mathcal K$ is invariant for $W$. Hence
	\[
	\Delta_S=P_{\mathcal K}\Delta_W|_{\mathcal K},
	\qquad S^nJ=W^nJ .
	\]
	Since $J\mathcal H\subseteq\mathcal K$, it follows that
	\[
	J^*\Delta_S S^nJ=J^*\Delta_W W^nJ .
	\]
	
	The operator $W$ is the direct sum of the two Brownian blocks
	$B_\sigma(U)$ and $B_\sigma(L)$ and the isometry $V_{\mathcal H}$.
	By Lemma~\ref{lem:brownian}, the defect of each Brownian block is $0\oplus\sigma^2I$.
	The lower components of $Jh$ in these two blocks are
	$\sigma^{-1/2}Yh$ and $\sigma^{-1/2}Zh$, respectively. After applying
	$W^n$, they become $\sigma^{-1/2}U^nYh$ and
	$\sigma^{-1/2}L^nZh$. Thus
	\begin{equation}\label{eq:concrete-defect-moments}
		\begin{aligned}
			J^*\Delta_S S^nJ
			&=\sigma\bigl(Y^*U^nY+Z^*L^nZ\bigr)\\
			&=\sigma\bigl(X^*V_{\mathcal D}^{\,n}X+2Y^*U^nY\bigr),
			\qquad n\geq 0,
		\end{aligned}
	\end{equation}
	where the last equality follows from $Z=(X,Y)^{\mathrm{tr}}$ and
	$L=V_{\mathcal D}\oplus U$.
	
	Taking $n=0$ in \eqref{eq:concrete-defect-moments}, we obtain
	\[
	J^*\Delta_SJ=\sigma A,
	\qquad A=X^*X+2Y^*Y.
	\]
	The $(0,0)$ coordinate of $Xh$ is $h$, so $\|Xh\|\geq\|h\|$ and
	$X^*X\geq I_{\mathcal H}$.
	
	Suppose that $S^*S J\mathcal H\subseteq J\mathcal H$. Then
	$\Delta_S J\mathcal H\subseteq J\mathcal H$, and therefore
	\[
	\Delta_SJ=JJ^*\Delta_SJ=\sigma JA.
	\]
	Taking adjoints gives $J^*\Delta_S=\sigma AJ^*$. Since
	$J^*S^nJ=T^n$, equation \eqref{eq:concrete-defect-moments} yields
	\begin{equation}\label{eq:concrete-type-II-moments}
		AT^n=X^*V_{\mathcal D}^{\,n}X+2Y^*U^nY,
		\qquad n\geq 1.
	\end{equation}
	
	Write $c_m=a_m/(m+1)$, where $a_m$ is the coefficient in {\rm \eqref{series}}.
	We compute the two terms on the right of
	\eqref{eq:concrete-type-II-moments}. Under $V_{\mathcal D}^{\,n}$,
	the $(j,p)$ coordinate of $Xh$ moves to $(j+n,p)$. If $j+p=m$,
	the corresponding coefficients in $Xh$ and $Xg$ are $c_m$ and
	$c_{m+n}$. There are $m+1$ such pairs $(j,p)$, and their total
	contribution to $X^*V_{\mathcal D}^{\,n}X$ is
	\[
	(m+1)c_m c_{m+n}\,T^{m+n}T^{*m}.
	\]
	Similarly, the coordinate of $U^nYh$ at $-q$ is the coordinate of
	$Yh$ at $-q-n$, namely $b_{q+n}T^{q+n+1}h$. It follows that
	$$
		X^*V_{\mathcal D}^{\,n}X =T^nK_n,\quad
		 K_n=\sum_{m=0}^{\infty}
		(m+1)c_m c_{m+n}\,T^mT^{*m},
		$$
	$$
		Y^*U^nY=D_nT^n,
		\quad D_n=\sum_{q=0}^{\infty}
		b_q b_{q+n}\,T^{*(q+1)}T^{q+1}.
	$$
	Both series converge in operator norm. Indeed, the coefficients $b_q$
	are positive and decreasing, and {\rm \eqref{coeffbounds}} and {\rm \eqref{growth}} give
	\[
	\sum_{q=0}^{\infty} b_q^2\|T^{q+1}\|^2 < \infty.
	\]
	In particular, $0\leq D_n\leq Y^*Y$. The coefficients $c_m$ are also
	positive and decreasing, with $c_m\to0$. For the series defining $K_n$,
	we have the summable majorant
	\[
	(m+1)c_m c_{m+n}\|T^mT^{*m}\|
	\leq (m+1)c_m^2\|T^m\|^2
	\leq \frac{\|T^m\|^2}{(m+1)^{3/2}} .
	\]
	For each fixed $m$, the term on the left tends to zero as $n\to\infty$.
	Consequently, $\|K_n\|\to0$.
	
	Equation \eqref{eq:concrete-type-II-moments} now becomes
	\begin{equation}\label{eq:concrete-type-II-powers}
		(A-2D_n)T^n=T^nK_n .
	\end{equation}
	Since $D_n\leq Y^*Y$, we have $A-2D_n\geq X^*X\geq I_{\mathcal H}$.
	Hence
	\[
	\|T^n\|\leq\|(A-2D_n)T^n\|
	=\|T^nK_n\|
	\leq\|T^n\|\,\|K_n\|.
	\]
	Choosing $n$ so large that $\|K_n\| < 1$, we obtain $T^n=0$.
	
	It remains to rule out a nonzero nilpotent $T$. If $T\ne0$, let
	$r\geq1$ be the largest integer such that $T^r\ne0$. In the series
	for $T^rK_r$, all terms with $m\geq1$ vanish because they contain
	$T^{r+m}$. Since $c_0=1$, the remaining term is $c_rT^r$.
	Thus \eqref{eq:concrete-type-II-powers} gives
	\[
	(A-2D_r)T^r=c_rT^r.
	\]
	But $A-2D_r\geq I_{\mathcal H}$ and $0<c_r< 1$, so
	$\|T^r\|\leq c_r\|T^r\|$. This contradicts the choice of $r$.
	
	Conversely, suppose that $T=0$. Then $Y=0$, and the only nonzero
	coordinate of $Xh$ is its $(0,0)$ coordinate, which equals $h$.
	Thus $X^*X=I_{\mathcal H}$ and $X^*V_{\mathcal D}^{\,n}X=0$ for
	$n\geq1$. By \eqref{eq:concrete-defect-moments},
	\[
	J^*\Delta_SJ=\sigma I_{\mathcal H},
	\qquad J^*\Delta_SS^nJ=0 \quad(n\geq1).
	\]
	Also, $J^*S^nJ=T^n=0$ for $n\geq1$. It follows that
	$(\Delta_SJ-\sigma J)^*S^nJ=0$ for every $n\geq0$. By minimality,
	the subspaces $S^nJ\mathcal H$, $n\geq0$, have dense linear span
	in $\mathcal K$. Therefore $\Delta_SJ=\sigma J$, which proves
	$S^*S J\mathcal H\subseteq J\mathcal H$.
\end{proof}

\medskip

\section{Commutant liftings under growth conditions}
\label{sec:comm}
A well-known result of Sz.-Nagy--Foias asserts that if $T$ is a
contraction and $V$ is a minimal isometric lifting of $T$, then every commutant
$A$ of $T$ admits a lifting $B$ which commutes with $V$, such that
$\|B\|=\|A\|$ (see \cite[Ch.~II, Theorem~2.3]{NF}). Other generalizations of this result concerning the weighted commutant liftings are later obtained
(for instance, in \cite{BFF}).

Our purpose in this section is to obtain a version of the commutant lifting
theorem for the operators satisfying the condition \eqref{growth}, in the
context of $2$-isometric liftings. For this we use some arguments and notation
from the preceding section, as well as some new arguments introduced here.

For $T\in \mathcal{B}(\h)$ we denote its commutant
$\{T\}'=\{A\in \mathcal{B}(\h):AT=TA\}$. If
$\R=\bigoplus_\gamma\h_\gamma$, with $\h_\gamma=\h$, is a Hilbert
direct sum of copies of $\h$, and if $G\in \mathcal{B}(\h)$, we define
$\pi(G):\R\to\R$ by $\pi(G)\{h_\gamma\}_\gamma=\{Gh_\gamma\}_\gamma$
for $\{h_\gamma\}_\gamma\in\R$, $h_\gamma\in\h$. Then
$\|\pi(G)\|\le\|G\|$, $\pi(G)^*=\pi(G^*)$ and
$\pi(GG')=\pi(G)\pi(G')$ for $G,G'\in \mathcal{B}(\h)$.

We begin with two results useful for our purpose.
\begin{proposition}\label{prop:prelift}
Let $T\in \mathcal{B}(\h)$ satisfy \eqref{growth} and let $\eta>0$ be a scalar.
The following statements hold.
\begin{itemize}
\item[\textup{(i)}] There exist a Hilbert direct sum $\el$ of copies of $\h$, and an
analytic $2$-isometry $R$ on $\el$ commuting with $\pi(G)\in \mathcal{B}(\el)$ for
every $G\in \mathcal{B}(\h)$.
\item[\textup{(ii)}] There exist a closed subspace $\m\subset\el$ and a bounded
surjection $Q:\m\to\h$ such that
\begin{align}
 R\m&\subset\m,& QR|_{\m}&=TQ,\label{qr}\\
 \pi(A)\m&\subset\m,& Q\pi(A)|_{\m}&=AQ\qquad(A\in\{T\}').\label{qa}
\end{align}
\end{itemize}

Moreover, if $\widetilde J _{\h} :\h\to\el$ is a distinguished coordinate inclusion and $\JM:\m\to\el$ is the embedding mapping, then $\|\JM Q^*-\widetilde J _{\h}\|<\eta$.
\end{proposition}
\begin{proof}
Assume $T\in \mathcal{B}(\h)$ with $G(T)<+\infty$ as in \eqref{growth}.
On $\D=\ell^2(\Z,\h)$ let $U$ be the bilateral shift, i.e.,
$(Ud)(q)=d(q-1)$ for $d\in\D$, $q\in\Z$, and let $V_{\D}$ on
$\EE=\ell^2(\N,\D)$, $J_{\D}:\D\to\EE$ be the forward shift on
$\EE$, respectively the embedding mapping of $\D$ into $\EE$.

For a scalar $\sigma>0$ consider the Brownian operator matrix
\[
 B_{\sigma}=\begin{pmatrix}V_{\D}&\sigma J_{\D}\\0&U\end{pmatrix},
 \qquad
 B_\sigma^n=\begin{pmatrix}V_{\D}^n &\sigma C_n\\0&U^n\end{pmatrix},
\]
where $C_nd=(U^{n-1}d,\ldots,Ud,d,0,\ldots)$ for $n\ge1$. From
Lemma~\ref{lem:brownian} we have that $B_{\sigma}$ is an analytic
$2$-isometry on $\EE\oplus\D$, while Proposition~\ref{prop:factor} gives the factorization
$T^n=X^*C_nY$ $(n\ge1)$ with respect to two operators $X:\h\to\EE$ and
$Y:\h\to\D$.

Let $V_{\h}$ be the forward shift on $\ell^2(\N,\h)$ and
$R=B_{\sigma}\oplus V_{\h}$ on $\el=\FF\oplus\ell^2(\N,\h)$, where
$\FF=\EE\oplus\D$. Clearly, $\el$ is a Hilbert space obtained by a direct
sum of copies of $\h$, having in view the structures of $\D$ and $\EE$.
Also remark that $R$ is a $2$-isometry.

Consider the operators $E,Z_0,Z_1:\h\to\el$, where
\[
 E:=\widetilde J _{\h}= [0\quad\JH]^{\mathrm{tr}}:\h\to\FF\oplus\ell^2(\N,\h),
\]
is the distinguished coordinate inclusion and
\[
 \begin{aligned}
 Z_0&=[\frac{1}{\sqrt{ \sigma}}\,X\quad 0\quad\JH]^{\mathrm{tr}}
      :\h\to\EE\oplus\D\oplus\ell^2(\N,\h),\\
 Z_1&=[0\quad  \frac{1}{\sqrt{ \sigma}} \,Y\quad\JH]^{\mathrm{tr}}
      :\h\to\EE\oplus\D\oplus\ell^2(\N,\h).
 \end{aligned}
\]
As usual, $[\cdot]^{\mathrm{tr}}$ means the column matrix. It is obvious
that $Z_0^*Z_1=I_{\h}$, while $E=\widetilde J _{\h}$ is an embedding mapping of $\h$ into $\mathcal{L}$. On the other hand, it is easy to see that
$Z_0,Z_1$ and $R$ satisfy
\begin{equation}\label{moments}
 Z_0^*R^nZ_1=\frac{1}{\sqrt{ \sigma}}\,X^*(\sigma C_n)(\frac{1}{\sqrt{ \sigma}}\,Y)
             =T^n\qquad(n\ge 1),
\end{equation}
having in view \eqref{factor}.

Now from the definitions of $X,Y$ in terms of $T$ (by
Proposition~\ref{prop:factor}) and taking account of the coordinates of
$Z_0,Z_1$, we firstly infer that if $A\in \mathcal{B}(\h)$ and $AT=TA$ then $\pi(A) Y=YA$ and $\pi(A^*)X=XA^*$ because $A^*T^*=T^*A^*$. These identities imply
\[
 Z_0^*\pi(A)=AZ_0^*,\qquad \pi(A)Z_1=Z_1A .
\]
On the other hand, the structure of $R$ on the Hilbert direct sum $\el$ of
copies of $\h$ (by that of $B_{\sigma}$ and $V_{\h}$) shows that
$\pi(G)R=R\pi(G)$ on $\el$, for every $G\in \mathcal{B}(\h)$.

Let $\m=\bigvee_{n\ge0}R^n Z_1\h$ and $Q=Z_0^*|_{\m}$. Since
$Z_0^*Z_1=I_{\h}$ and $Z_1\h\subset\m$, it follows that
$Q:\m\to\h$ is surjective. But for $A\in\{T\}'$, $n\ge0$ and
$h\in\h$ we have (by those quoted before)
\[
 \pi(A)R^nZ_1h=R^n\pi(A)Z_1h=R^nZ_1Ah.
\]
So $\pi(A)\m\subset\m$ and
$Q\pi(A)|_{\m}=Z_0^*\pi(A)|_{\m}=AZ_0^*|_{\m}=AQ$.
These are the relations in \eqref{qa}.

Now we have $R\m\subset\m$, and for $n,h$ as above we obtain
(by \eqref{moments})
\[
 QR(R^nZ_1h)=Z_0^*R^{n+1}Z_1h=T^{n+1}h=TQ(R^nZ_1h),
\]
which gives $QR|_{\m}=TQ$. Therefore the relations \eqref{qr} are true.

Finally, if $\JM:\m\to\el$ is the natural inclusion, then the definition of $Q$ yields $\JM Q^*=P_{\m} Z_0$, where $P_{\m}=J_{\m}J_{\m}^*$ is the orthogonal
projection in $\mathcal{B}(\mathcal{L})$ on $\m$. Since $Z_1\h\subset\m$ and
$Z_0h=Eh+(\frac{1}{\sqrt{\sigma}} Xh\oplus0\oplus0)\in\el$ for $h\in\h$, where $E=\widetilde J _{\h} :\h\to\el$ is defined as above, we infer that
\[
 \begin{aligned}
 \|\JM Q^*-E\|
 &\le\|P_{\m}Z_0-P_{\m}E\|+\|(I-P_{\m})(E-Z_1)\|
       +\|(I-P_{\m})Z_1\|\\
 &\le\|Z_0-E\|+\|E-Z_1\|=\frac{1}{\sqrt{\sigma}} (\|X\|+\|Y\|).
 \end{aligned}
\]
Here we have used the fact that $(I-P_{\m})Z_1=0$ and the definitions of
$Z_0,Z_1$. This shows that for every $\eta>0$ one can choose $\sigma> \eta ^{-2} (1+ \|X\|+\|Y\|)^{2}$ to obtain $\|\JM Q^*-\widetilde J _{\h} \|<\eta$.
This proves all the assertions of the proposition.
\end{proof}

Remark that the $2$-isometry $R$ constructed above is related to the operator $T$ by
the relation \eqref{moments}. In order to extract from this a
$2$-isometric lifting for $T$, we will change the domain of the operator
$Q$ inside the ambient Hilbert space to make a coisometry ($Q$ being just
surjective). It is given in the following.

\begin{theorem}\label{thm:coisometry}
Let $\el$ be a Hilbert direct sum of copies of $\h$, and let
$E=\widetilde{J} _{\h} :\h\to\el$ be as in Proposition~\ref{prop:prelift}. Then for every
$\varepsilon>0$ there exists $\eta>0$ such that:
\begin{itemize}
\item[\textup{(a)}] For each closed subspace $\m\subset\el$ and $M\in \mathcal{B}(\m,\h)$
with $\|\JM M^*-E\|<\eta$, where $\JM$ is the natural inclusion, there is
a positive invertible operator $D\in \mathcal{B}(\h)$ with
$\|D\|\|D^{-1}\|\le1+\varepsilon$.
\item[\textup{(b)}] The operator $\widetilde Q=M(\pi(D)|_{\m})^{-1}:
\pi(D)\m\to\h$ is a coisometry.
\end{itemize}
\end{theorem}
\begin{proof}
\textit{Step 1.} Let $\m$ and $M$ be as in (a), and take $\varepsilon>0$.
Choose $\sigma$ with $0<\sigma< \frac{1}{16}$ such that
$\sqrt{(1+\sigma)/(1-\sigma)}\le1+\varepsilon$.

Set $\eta=\sigma/8$ and let $G\in \mathcal{B}(\h)$, $G=G^*$ with $\|G-I\|\le\sigma$.
Then $(1-\sigma)I_{\h}\le G\le(1+\sigma)I_{\h}$, therefore $G$ is
positive and invertible (as $0<1-\sigma$). Let
$M_G=J^*_{\m}\pi(G)|_{\m}$ and
$L=\pi(G^{1/2})|_{\m}:\m\to\ka:=\pi(G^{1/2})\m$. We have $L^*L=M_G$, so
$L$ is invertible from $\m$ onto $\ka$ ($\ka$ is closed because $\pi(G^{1/2})$
is invertible on $\el$).

Define $\widetilde Q:\ka\to\h$ by $\widetilde Q=ML^{-1}$. Then
\begin{equation}\label{coid}
 \widetilde Q\widetilde Q^*=ML^{-1}(L^{-1})^*M^*
 =M(L^*L)^{-1}M^*=MM_G^{-1}M^*,
\end{equation}
and so the conclusion in (b) means $MM_G^{-1}M^*=I_{\h}$. It is
equivalent to get $G=\Psi(G)$ for the map
\begin{equation}\label{psi}
 \Psi(G)=G+MM_G^{-1}M^*-I_{\h}\qquad(G\in\mathcal B_\sigma),
\end{equation}
where
\[
 \mathcal B_\sigma=\{G\in \mathcal{B}(\h):G=G^*,\ \|G-I_{\h}\|\le\sigma\}.
\]
This closed ball in the real Banach space of bounded selfadjoint operators
is complete. This will allow us to obtain the desired operator as a
fixed point by iterating the map.

For this purpose we have for $G\in\mathcal B_\sigma$ that
$(1-\sigma)I_{\h}\le G\le(1+\sigma)I_{\h}$. Applying the estimate on
each coordinate and then compressing
to $\m$ one obtains $(1-\sigma)I_{\m}\le M_G\le(1+\sigma)I_{\m}$.
Hence $\Psi(G)$ is well defined and selfadjoint. Moreover, we get
\[
 \|M_G^{-1}\|\le\frac{1}{1-\sigma},\qquad
 \|M_G^{-1}-I_{\m}\|=\|M_G^{-1}(I_{\m}-M_G)\|
 \le\frac{\sigma}{1-\sigma}.
\]

\prfpart{Step 2.} Now we show that the mapping $\Psi$ is contractive.
Denote $H_G=\JM M_G^{-1}M^*:\h\to\el$. Since $\|\JM M^*-E\|<\eta$
(as in (a)) and $\JM,E$ are isometries, it follows that $\|M^*\|\le1+\eta$.

Now for $\sigma\le1/16$ and $\eta=\sigma/8$ (with the above choice), we
first have
\[
 H_G-E=\JM(M_G^{-1}-I_{\m})M^*+(\JM M^*-E),
\]
whence we infer
\[
 \|H_G-E\|\le\frac{\sigma}{1-\sigma}(1+\eta)+\eta
 =\frac{\sigma+\eta}{1-\sigma}=:\theta\le\frac{3}{40}<\frac{1}{10}.
\]
For $G_0,G_1\in\mathcal B_\sigma$ put $H=G_0-G_1$. Then
$M_{G_0}-M_{G_1}=J^*_{\m}\pi(H)\JM$. The inverse differences formula gives
\[
 M_{G_0}^{-1}-M_{G_1}^{-1}
 =-M_{G_0}^{-1}(M_{G_0}-M_{G_1})M_{G_1}^{-1},
\]
and therefore
\[
 \begin{aligned}
 \Psi(G_0)-\Psi(G_1)
 &=H-MM_{G_0}^{-1}\JM^*\pi(H)\JM M_{G_1}^{-1}M^*\\
 &=H-H_{G_0}^*\pi(H)H_{G_1}.
 \end{aligned}
\]
Here the first $H$ comes from the term $G_0$ in the definition of $\Psi$.
As $\pi(H)E=EH$ and $E^*E=I_{\h}$, we may replace $H$ by $E^*\pi(H)E$
in the last relation. Thus one obtains
\[
 \Psi(G_0)-\Psi(G_1)
 =(E-H_{G_0})^*\pi(H)E+H_{G_0}^*\pi(H)(E-H_{G_1}).
\]
The first term has norm at most $\theta\|H\|$, since $\|\pi(H)\|\le\|H\|$
and $\|E\|\le1$. In the second term we use $\|H_{G_0}\|\le1+\theta$ and
$\|E-H_{G_1}\|\le\theta$. We get
\[
 \|\Psi(G_0)-\Psi(G_1)\|\le\theta(2+\theta)\|G_0-G_1\|
 \le\tfrac12\|G_0-G_1\|
\]
for every $G_0,G_1\in\mathcal B_\sigma$. Hence the mapping $\Psi$ is
contractive on $\mathcal B_\sigma$.

\prfpart{Step 3.} We want to apply the Banach fixed-point theorem for $\Psi$.
This states that a contraction of a nonempty complete metric space into
itself has a unique fixed point in that space,
and that the successive iterates from any point converge to it. So we apply
this theorem for the contraction $\Psi$ on the metric space $\mathcal B_\sigma$
with respect to the metric induced by the norm from $\mathcal{B}(\h)$. Thus we need to show that $\Psi(\mathcal B_\sigma)\subset\mathcal B_\sigma$, and to construct
the iterates for $\Psi$.

Firstly, we have $I_{\h}\in\mathcal B_\sigma$ and $\Psi(I_{\h})=MM^*$.
Since $\JM^*\JM=I_{\m}$ and $E^*E=I_{\h}$, we obtain
\[
 \Psi(I_{\h})-I_{\h}=MM^*-I_{\h}
 =(\JM M^*)^*(\JM M^*-E)+(\JM M^*-E)^*E.
\]
It follows that $\|\Psi(I_{\h})-I_{\h}\|\le(2+\eta)\eta<\sigma/2$,
because $\eta=\sigma/8<1$. Now for $G\in\mathcal B_\sigma$ the
contractivity of $\Psi$ and the preceding inequality give
\[
 \begin{aligned}
 \|\Psi(G)-I_{\h}\|
 &\le\|\Psi(G)-\Psi(I_{\h})\|+\|\Psi(I_{\h})-I_{\h}\|\\
 &<\tfrac12\|G-I\|+\tfrac{\sigma}{2}\le\sigma .
 \end{aligned}
\]
Having also in view that $\Psi(G)$ is selfadjoint, we conclude that
$\Psi(\mathcal B_\sigma)\subset\mathcal B_\sigma$.

Next, starting from $G_0=I_{\h}$ we obtain the iterates
\[
 G_1=MM^*,\qquad
 G_{n+1}=G_n+MM_{G_n}^{-1}M^*-I_{\h}\qquad(n\ge1).
\]
Since $G_n\in\mathcal B_\sigma$ for every $n\ge0$, by the Banach theorem
this sequence converges in operator norm to a unique fixed point
$G\in\mathcal B_\sigma$, that is, $\Psi(G)=G$. Hence from \eqref{psi} we get
$MM_G^{-1}M^*=I_{\h}$.

Finally, because $(1-\sigma)I_{\h}\le G\le(1+\sigma)I_{\h}$ and
$\sigma<1$, it follows that the square root $D=G^{1/2}$ is an invertible
operator. Also, the above inequalities and the choice of $\sigma$ yield
\[
 \|D\|\|D^{-1}\|\le\sqrt{\frac{1+\sigma}{1-\sigma}}\le1+\varepsilon .
\]
But for this $D$ (inferred from the fixed point $G$) we get by \eqref{coid} that
$\widetilde Q\widetilde Q^*=MM_G^{-1}M^*=I_{\h}$, that is,
$\widetilde Q$ is a coisometry. This proves assertions (a) and (b) of the theorem.
\end{proof}

Now we state and prove the main result of this section.

\begin{theorem}\label{thm:commutant}
Let $T\in \mathcal{B}(\h)$ be such that $G(T)<+\infty$. Then for every scalar
$\varepsilon>0$ there are an analytic  $2$-isometry $S=S_{T,\varepsilon}$ on a Hilbert
space $\ka$ and an isometry $J:\h\to\ka$ such that $J^*S=TJ^*$.

Moreover, for every $A\in\{T\}'\subset \mathcal{B}(\h)$ there exists
$\widetilde A\in\{S\}'\subset \mathcal{B}(\ka)$ such that
$J^*\widetilde A=AJ^*$ and $\|A\|\le\|\widetilde A\|\le(1+\varepsilon)\|A\|$.
Additionally, the mapping $\Phi:\{T\}'\to\{S\}'$ given by
$\Phi(A)=\widetilde A$ is a unital algebra homomorphism.
\end{theorem}
\begin{proof}
Let $T\in \mathcal{B}(\h)$ and $\varepsilon>0$ be as in the theorem. We take $\delta$
with $0<\delta<\frac{1}{16}$ and $(1+\delta)/(1-\delta)<(1+\varepsilon)^2$, and put
$\eta=\delta/8$. Apply Proposition~\ref{prop:prelift} with this value of $\eta$ to obtain the $2$-isometry $R=B_\sigma\oplus V_{\h}$ on
$\el$ (with $ \sigma$ chosen as in the proof of Proposition~\ref{prop:prelift}), the embedding $E=\widetilde J_{\h}$ and the coordinate action $\pi$ from
Proposition~\ref{prop:prelift}. Also in the notation of that proposition we take
\begin{equation}\label{MQ}
 \m=\bigvee_{n\ge0}R^nZ_1\h,\qquad Q=Z_0^*|_{\m}.
\end{equation}
Denote $R_0=R|_{\m}$ and $A_0=\pi(A)|_{\m}$ for $A\in\{T\}'$.
By the inclusions from \eqref{qr} and \eqref{qa} we have
$R_0,A_0\in \mathcal{B}(\m)$, and they satisfy
\begin{equation}\label{intertwinings}
 QR_0=TQ,\qquad QA_0=AQ,\qquad R_0A_0=A_0R_0 .
\end{equation}
For the third identity we have in view that $R\pi(A)=\pi(A)R$ (by
Proposition~\ref{prop:prelift}(i)). Also, from the proof of this proposition
we have $QZ_1=Z_0^*Z_1=I$, which gives a right inverse for $Q$.
We want to use $Q^*$ as an embedding of $\h$ into $\m$, which is possible by multiplying $Q$ with another operator, as follows.

Notice from the last assertion of Proposition~\ref{prop:prelift} that
$\|\JM Q^*-E \|<\eta$. Thus by Theorem~\ref{thm:coisometry} there is a
positive invertible $D\in \mathcal{B}(\h)$ with $\|D\|\|D^{-1}\|\le1+\varepsilon$.
Set
\begin{equation}\label{KLQ}
 \ka=\pi(D)\m,\qquad L=\pi(D)|_{\m}:\m\to\ka,\qquad
 \widetilde Q=QL^{-1}:\ka\to\h .
\end{equation}
Since $\pi(D)$ is invertible on $\el$, it follows that $\ka$ is closed and
$L^{-1}=\pi(D)^{-1}|_{\ka}$. In particular $\|L\|\le\|D\|$ and
$\|L^{-1}\|\le\|D^{-1}\|$. Also,
from Theorem~\ref{thm:coisometry}(b) we have
$\widetilde Q\widetilde Q^*=Q(L^*L)^{-1} Q^*=I_{\h}$.
Consequently $J=\widetilde Q^*$ is an isometry from $\h$ into $\ka$.

Now because $R\pi(G)=\pi(G)R$ for every $G\in \mathcal{B}(\h)$ (by
Proposition~\ref{prop:prelift}), for $\ell\in\m$ one has
\begin{equation}\label{RL}
 RL\ell=R\pi(D)\ell=\pi(D)R\ell=LR_0\ell\in\ka,
\end{equation}
which means that $R\ka\subset\ka$. Let $S=R|_{\ka}$. So $S$ is an
analytic $2$-isometry on $\ka$ such that $SL=LR_0$. Since $\widetilde QL=Q$,
we infer for each $k=L\ell$ and using \eqref{RL} that
\[
 \widetilde QSk=\widetilde QSL\ell=\widetilde QLR_0\ell
 =QR_0\ell=TQ\ell=T\widetilde Qk .
\]
Written another way, this gives $J^*S=TJ^*$, meaning that $S$ is a lifting
for $T$. This provides the first statement of the theorem.

For the second assertion, let $A\in\{T\}'$, i.e., $AT=TA$, and put
$\widetilde A=LA_0L^{-1}\in \mathcal{B}(\ka)$. Using the definitions from \eqref{MQ},
\eqref{KLQ} and the relations \eqref{intertwinings} we obtain separately
\[
 S\widetilde AL=SLA_0=LR_0A_0=LA_0R_0=\widetilde ALR_0=\widetilde ASL
\]
and
\[
 \widetilde Q\widetilde AL=\widetilde QLA_0=QA_0=AQ=A\widetilde QL .
\]
By multiplying with $L^{-1}$ to the right in these relations we get
$S\widetilde A=\widetilde AS$, i.e., $\widetilde A\in\{S\}'$, and
$\widetilde Q\widetilde A=A\widetilde Q$. The latter identity means
$J^*\widetilde A=AJ^*$, which means that $\widetilde A$ is a lifting for $A$.

In addition, the mapping $A\mapsto\widetilde A$ from $\{T\}'$ into
$\{S\}'$ is obviously linear, and the invariance of $\m$ under $R$ and
$\pi(A)$ gives $(AB)_0=A_0B_0$ for $A,B\in\{T\}'$. This leads to the relation $\widetilde{AB}=\widetilde A\widetilde B$ for $A,B\in\{T\}'$,
and clearly $\widetilde I_{\h}=I_{\ka}$. So $\Phi$ with
$\Phi(A)=\widetilde A$ is a unital algebra homomorphism from $\{T\}'$
into $\{S\}'$.

Finally, since $J^*J=I_{\h}$ we have $A=J^*\widetilde A J$, and
$\|A\|\le\|\widetilde A\|$. Also $\|A_0\|\le\|\pi(A)\|\le\|A\|$, whence by Theorem~\ref{thm:coisometry} (a),
\[
 \|\widetilde A\|\le\|L\|\|A_0\|\|L^{-1}\|\le \|D\|\|D^{-1}\|\|A_0\| \le(1+\varepsilon)\|A\|.
\]
The second assertion is proved, and this completes the proof.
\end{proof}

\begin{remark}\label{rem:common-lifting-minimality}
	\rm
The construction before may give a different pair $(S,J)$ for each
$\varepsilon>0$. But the minimality condition for $S$ on $\ka$ is not
ensured by this construction. It remains open whether the homomorphism $\Phi$ in Theorem \ref{thm:commutant} can always be chosen isometric, and whether one can
also impose the minimality $\ka=\bigvee_{n\ge0}S^nJ\h$.
\end{remark}
\begin{remark}\label{rem:common-lifting-square-estimate}
	\rm

The same conclusion as in Theorem \ref{thm:commutant} holds under the condition \eqref{squares}. Indeed, the proof of Proposition \ref{prop:square-estimate} gives bounded $X,Y$ with precisely the coordinate formulas of Proposition \ref{prop:factor}. The finite sum giving $X^*C_nY=T^n$ and both coordinate intertwining identities in Proposition \ref{prop:prelift} still hold. Thus Proposition~\ref{prop:prelift} remains valid under \eqref{squares} for every prescribed $\eta>0$. Theorems \ref{thm:coisometry} and \ref{thm:commutant} use no further estimate on the powers of $T$. For each fixed $\varepsilon$ the resulting lifting is analytic, by \eqref{RL}. Whether it can be chosen both minimal and common to the entire commutant is a separate question.
	\end{remark}

An important remark at the end of this paper is that all the growth conditions here used, namely \eqref{growth} and those from Corollary~\ref{cor:growth} and Proposition~\ref{prop:square-estimate}, ensure that both $T$ and $T^*$ admit minimal and analytic $2$-isometric liftings. In particular, if $T$ satisfies \eqref{growth} then $\|T^n\|=O[(n+1)^{3/4}]$ as $n\to\infty$, which is a weaker condition than that in Corollary~\ref{cor:growth}\textup{(ii)}. The estimate $\|T^n\|=O((n+1)^{1/4})$ alone does not guarantee a $2$-isometric lifting. More precisely, even $\alpha=\frac14$ in the condition \textup{(i)} from Corollary~\ref{cor:growth} is a critical point in this sense, as one can see in the following proposition.

\begin{proposition}\label{prop:quarter-power-no-lifting}
Let $\h=\ell^2(\N,\C)$ and $\ka=\h\oplus\h$. There exists a bounded operator $T$ on $\ka$ and a constant $C>1$ such that
\[
 (n+1)^{1/4}\le\|T^n\|\le C(n+1)^{1/4}\qquad(n\ge1),
\]
and $T$ admits no $2$-isometric lifting.
\end{proposition}

\begin{proof}
Consider the sequence of Rudin--Shapiro signs $\{a_j\}_{j\ge0}$, where $a_0=1$, $a_{2j}=a_j$, $a_{2j+1}=(-1)^j a_j$. From \cite[Section~2, (5)]{Balister} there is a constant $C>0$ such that
\begin{equation}\label{eq:quarter-interval}
 \sup_{|z|=1}\left|\sum_{j=0}^{m-1}a_{p+j}z^j\right|
 \le C\sqrt m\qquad(p\ge0,\ m\ge1).
\end{equation}

On $\h$ let $\{e_j\}_{j\ge0}$ be the standard orthonormal basis.
Put $d_j=(j+1)^{1/4}$ and define the weighted shift $W$ on $\h$ and the weighted Hankel matrix $\Gamma=(\Gamma_{i,j})_{i,j\ge0}$ from $\{0\}\oplus\h$ into $\h\oplus\{0\}$ by
\[
 We_j=\frac{d_{j+1}}{d_j}e_{j+1},\qquad
 \Gamma_{i,j}=\frac{a_{i+j}}{(i+j+1)d_i d_j}\qquad(i,j\ge0).
\]
Since $(i+j+1)^2\ge(i+1)(j+1)$ and $|a_{i+j}|=1$, we have
\[
 |\Gamma_{i,j}|^2\le\frac{1}{(i+1)^{3/2}(j+1)^{3/2}}.
\]
Summing over $i,j\ge0$ shows that $\Gamma$ is Hilbert--Schmidt and hence bounded.

Now define the operator $T$ on $\ka$ with representation
\begin{equation}\label{eq:quarter-block}
 T=\begin{pmatrix}W^*&\Gamma\\0&W\end{pmatrix}.
\end{equation}
We have $W^*\Gamma=\Gamma W$ since the two matrices have the same $(i,j)$ entry, namely $a_{i+j+1}/[(i+j+2)d_i d_j]$. Thus,
\begin{equation}\label{eq:quarter-powers}
 T^n=\begin{pmatrix}W^{*n}&H_n\\0&W^n\end{pmatrix},\qquad
 H_n=n\Gamma W^{n-1},\qquad
 (H_n)_{i,j}=\frac{n\,a_{n-1+i+j}}{(n+i+j)d_i d_j}.
\end{equation}

Next we show that $\|H_n\|\le C_1n^{1/4}$ for some constant $C_1>0$ and $n\ge1$.
For this we fix $n$, and for $p,q,\ell\ge1$ let $B_{p,q,\ell}$ be the matrix with entries $a_{n-1+i+j}$ when $i<p$, $j<q$ and $i+j<\ell$, and zero elsewhere. For $m=\min\{\ell,p+q-1\}$, its action on a sequence $v=\{v_j\}_{j\ge0}$ is given by the coefficients of degrees $0$ through $p-1$ in the product
\[
 \left(\sum_{k=0}^{m-1}a_{n-1+k}z^k\right)
 \left(\sum_{j=0}^{q-1}v_jz^{-j}\right).
\]
Here the first $p$ coefficients of nonnegative degree are the first $p$ coordinates of $B_{p,q,\ell}v$. Then Parseval's identity on the unit circle in $\C$ and the inequality \eqref{eq:quarter-interval} give
\begin{equation}\label{eq:quarter-truncation}
 \|B_{p,q,\ell}\|\le C\sqrt m
 \le C\bigl(\sqrt{\min(\ell,p)}+\sqrt{\min(\ell,q)}\bigr).
\end{equation}

Let $c_p=p^{-1/4}-(p+1)^{-1/4}$, $h_\ell=n/(n+\ell-1)-n/(n+\ell)$ for $p,\ell\ge1$. So $c_p,h_\ell>0$, both sum to one, and $\sum_{p>i}c_p=d_i^{-1}$, $\sum_{\ell>i+j}h_\ell=n/(n+i+j)$. Therefore
\[
 H_n=\sum_{p,q,\ell\ge1}c_pc_qh_\ell B_{p,q,\ell}.
\]
We bound $H_n$ by using \eqref{eq:quarter-truncation}, where the two terms at the right contribute equally, by symmetry. Summing out $q$ leaves the bound $2C\sum_{p,\ell\ge1}c_ph_\ell\sqrt{\min\{\ell,p\}}$. To evaluate it, put $\delta_k=\sqrt{k}-\sqrt{k-1}$ and write
\[
 \sqrt{\min\{\ell,p\}}=\sum_{k=1}^{\min(p,\ell)}\delta_k.
\]
As $\delta_k>0$ $(k\ge1)$ one obtains
\[
 \sum_{p,\ell\ge1} c_p h_\ell\sqrt{\min\{\ell,p\}}
 =\sum_{k\ge1}\delta_k
    \left(\sum_{p\ge k}c_p\right)\left(\sum_{\ell\ge k}h_\ell\right)
 =\sum_{k\ge1}\frac{\delta_k n}{k^{1/4}(n+k-1)} .
\]
Now $\delta_k=1/(\sqrt k+\sqrt{k-1})\le k^{-1/2}$ and $n/(n+k-1)\le1$ for $k\le n$, $n/(n+k-1)\le n/k$ for $k>n$. So it follows that
\[
\begin{aligned}
 \|H_n\|&\le 2C\sum_{k\ge1}\frac{\delta_k n}{k^{1/4}(n+k-1)}
 \le 2C\left(\sum_{k=1}^{n}\frac1{k^{3/4}}
                 +n\sum_{k>n}\frac1{k^{7/4}}\right)
 \le \frac{32C}{3}\,n^{1/4},
\end{aligned}
\]
which is the required estimate for $\|H_n\|$.

By \eqref{eq:quarter-powers} and the preceding estimate of $\|H_n\|$ we get
\[
 (n+1)^{1/4}=\|W^n\|\le\|T^n\|\le\|W^n\|+\|H_n\|
 \le\left(1+\frac{32C}{3}\right)(n+1)^{1/4}.
\]
Consequently, $T^n$ has the two-sided estimate stated in the proposition.

Next suppose that $T$ admits a $2$-isometric lifting. By \cite[Thm.~2.1]{BS} it admits an analytic one, say $S$ on a Hilbert space $\el$ containing $\ka$ isometrically. So $S^*S\ge I$ and for $h\in\el$,
\[
 \|S^jh\|^2=\|h\|^2+j\bigl(\|Sh\|^2-\|h\|^2\bigr)\qquad(j\ge0).
\]
Let $p(z)=\sum_{k=0}^m t_kz^k$, where $m\ge1$. Then it is easy to show that
\[
\begin{aligned}
 m\|p(S)h\|^2
 &\le\sum_{j=0}^{m-1}\|S^jp(S)h\|^2
 \le\|p\|_\infty^2\sum_{k=0}^{2m-1}\|S^kh\|^2
 \le C_0m^2\|p\|_\infty^2\|h\|^2
\end{aligned}
\]
for some $C_0>0$. The middle inequality is that of Parseval applied to $p(z^{-1})\sum_{k=0}^{2m-1}S^kh\,z^k$. The other two follow from the above identity on $S^jh$ $(j\ge0)$.

Now put $p_N(z)=N^{-1}\sum_{k=N}^{2N-1}a_{k-1}z^k$. Then the interval bound yields $\|p_N\|_\infty\le C_0/\sqrt N$, hence by the above inequality we get for $p=p_N$ and $m=2N-1$, $B:=\sup_{N\ge1}\|p_N(S)\|<\infty$.

The analyticity of $S$ gives that the increasing union $\bigcup_{j\ge1}\ker S^{*j}$ is dense in $\el$. If $g\in\ker S^{*j}$ then $p_N(S)^*g=0$ for $N\ge j$. Since $\sup_{N\ge1}\|p_N(S)\|<\infty$, convergence on this dense union implies $p_N(S)^*g\to0$ in norm for every $g\in\el$. As $S$ is a lifting for $T$, one obtains $\langle p_N(T)h,f\rangle\to0$ as $N\to\infty$, for $h,f\in\ka$. But for $h=(0,e_0)$ and $f=(e_0,0)$ we have $\langle T^kh,f\rangle=(H_k)_{00}=a_{k-1}$, whence
\[
 \langle p_N(T)h,f\rangle
 =\frac1N\sum_{k=N}^{2N-1}a_{k-1}^2=1\qquad(N\ge1).
\]
The contradiction between the last two assertions shows that $T$ cannot have a $2$-isometric lifting. This completes the proof.
\end{proof}

Remark finally that the shift $W$ in \eqref{eq:quarter-block} is concave. It therefore has a $2$-isometric lifting. Thus at growth of order $1/4$ both outcomes occur. The lower bound of $T^n$ in Proposition~\ref{prop:quarter-power-no-lifting} leaves the separate hypothesis $\|T^n\|=o(n^{1/4})$ as $n\to\infty$ undecided by this example.

The same density argument gives a necessary condition on the adjoint
orbits of every operator admitting a two-isometric lifting.

\begin{proposition}\label{prop:adjoint-of-two-isometry}
If $T$ admits a two-isometric lifting, then
\begin{equation}\label{eq:adjoint-orbit-little-o}
 \lim_{n\to\infty}\frac{\|T^{*n}h\|}{\sqrt n}=0
 \qquad\text{for every }h\in\mathcal H.
\end{equation}
Consequently, for a two-isometry $V$, the adjoint $V^*$ admits a
two-isometric lifting if and only if $V$ is an isometry.
\end{proposition}

\begin{proof}
Choose an analytic two-isometric lifting $S$ of $T$ on $\mathcal K$
by \cite[Theorem 2.1]{BS}, and let $J:\mathcal H\to\mathcal K$ be the
isometry satisfying $S^*J=JT^*$. Write $\Delta_S=S^*S-I$. The identity
$S^{*n}S^n=I+n\Delta_S$ gives
\[
 \left\|\frac{S^{*n}}{\sqrt n}\right\|^2
 \le \frac1n+\|\Delta_S\|\qquad(n\ge1).
\]
Since $S$ is expansive and analytic, its powers have closed ranges with
zero intersection. Hence $\bigcup_{j\ge1}\ker S^{*j}$ is dense.
For each vector in this union, $S^{*n}$ vanishes for all sufficiently
large $n$. By the uniform bound above, $S^{*n}/\sqrt n$ therefore
converges strongly to zero on $\mathcal K$. Applying this to $Jh$ and
using $S^{*n}Jh=JT^{*n}h$ proves \eqref{eq:adjoint-orbit-little-o}.

Suppose now that $V^*$ admits a two-isometric lifting.
Taking $T=V^*$ in \eqref{eq:adjoint-orbit-little-o} and using the
two-isometric identity for $V$ gives, for every $h$,
\[
 0=\lim_{n\to\infty}\frac{\|V^nh\|^2}{n}
  =\lim_{n\to\infty}\left(\frac{\|h\|^2}{n}
                  +\|Vh\|^2-\|h\|^2\right)
  =\|Vh\|^2-\|h\|^2.
\]
Thus $V$ is an isometry. Conversely, if $V$ is an isometry, $V^*$ is
a contraction and hence has an isometric lifting.
\end{proof}

\noindent\textbf{Funding.}
This research received no external funding.

\noindent\textbf{Data availability.}
No datasets were generated or analyzed during this study.	
	
\bibliographystyle{amsplain}

\end{document}